\documentclass{article}

\usepackage{enumerate}
\usepackage{graphicx,graphics}
\usepackage{amsfonts}
\usepackage{amssymb}
\usepackage{amsthm}
\usepackage{amsmath}
\usepackage{mathrsfs,color}
\usepackage{listings}
\usepackage[all]{xy}
\usepackage{tikz-cd}

\usepackage{orcidlink}

\newtheorem{theorem}{Theorem}[section]
\newtheorem{lemma}[theorem]{Lemma}

\newtheorem{remark}[theorem]{Remark}
\newtheorem{corollary}[theorem]{Corollary}

\newtheorem{proposition}[theorem]{Proposition}
\newtheorem{example}[theorem]{Example}
\newtheorem{definition}[theorem]{Definition}

\title{Lipschitz set functions and metric measures}
\author{Roger Arnau \orcidlink{0000-0003-2544-8875}\\
\small Instituto Universitario de Matemática Pura y Aplicada,\\
\small Universitat Politècnica de València, Camino de Vera s/n, 46022 Valencia, Spain.\\
\small \textcolor[rgb]{0.00,0.00,0.84}{roger.arnau@upv.es}
\and
Álvaro González Cortés$^*$\footnote{Corresponding author} \orcidlink{0009-0001-2328-2173}\\
\small Instituto Universitario de Matemática Pura y Aplicada,\\
\small Universitat Politècnica de València, Camino de Vera s/n, 46022 Valencia, Spain.\\
\small \textcolor[rgb]{0.00,0.00,0.84}{agoncor@upv.es}
\and
Enrique A. Sánchez Pérez \orcidlink{0000-0001-8854-3154}\\
\small Instituto Universitario de Matemática Pura y Aplicada,\\
\small Universitat Politècnica de València, Camino de Vera s/n, 46022 Valencia, Spain.\\
\small \textcolor[rgb]{0.00,0.00,0.84}{easancpe@mat.upv.es}
}

\date{}

\begin{document}

\maketitle

\begin{abstract}
We study set functions defined on a $\sigma$-algebra and taking values in a metric space, with the aim of extending some basic principles of vector measure theory to a nonlinear setting. Additivity over disjoint unions is encoded by partial commutative monoids, and metric measures are introduced as set functions that become vector measures after a biLipschitz embedding of the codomain into a Banach space. We extend Fr\'echet--Nikod\'ym type metrics from scalar to vector measures and show that every metric measure factors through the resulting metric structure on the measurable sets and through the associated space of integrable functions, in analogy with the universal property of Lipschitz-free spaces. In the scalar case, the space of integrable functions is identified with a quotient of the Lipschitz-free space over the measure algebra. We also give an intrinsic description of metric measures in terms of Lipschitz homomorphisms of partial monoids, and we characterize the metric measures that admit integral representations with respect to a scalar control measure. The theory is illustrated by multiplicative set functions and by set-valued measures defined by Aumann integrals.
\end{abstract}

\noindent\textbf{Running title:} Metric measures.

\noindent\textbf{MSC 2020:} Primary: 	28B10; Secondary: 28B05, 51F30.

\noindent\textbf{Keywords:} vector measure, Lipschitz measure, metric measure,  partial commutative monoid, multiplicative measures.

\vspace{0.5cm}

\noindent\textit{Acknowledgments:}  This research was funded by 
the Agencia Estatal de Investigación, grant number PID2022-138342NB-I00. The second author was supported by a contract of the Programa de Ayudas de Investigación y Desarrollo (PAID-01-24), Universitat Politècnica de València.

\newpage

\section{Introduction}

The present paper extends some guiding principles of classical vector measure theory in Banach spaces \cite{diesuhl78, diestelmeasures} to a nonlinear, metric setting. In the linear theory, countable additivity, the space of integrable functions associated with a vector measure and its integration map and the Radon--Nikod\'ym Property (RNP) are the basic tools for the analysis, factorization and representation of set functions. The purpose of this paper is to study set functions with values in a metric space, where neither sums nor integrals are available a priori, and to determine to what extent these tools can be adapted to the metric setting.

This direction fits within the broader program of transporting methods from linear functional analysis, centered on bounded linear operators, to metric analysis, centered on Lipschitz maps \cite{Benya2000,Hei2001,Kalton2008}. In particular, recent work develops nonlinear counterparts of classical factorization results through spaces of integrable functions \cite{rueda2024optimal}, including Maurey--Rosenthal type factorizations for Lipschitz operators on Banach function spaces \cite{Achour2018,Caval2021}. Building on these ideas, we aim to formulate a metric notion of additivity and regularity that is compatible with the usual measure-theoretic arguments within a Lipschitz framework.

The connection with Lipschitz analysis that we propose is based on two observations. First, a measure induces a canonical metric structure on the underlying $\sigma$-algebra, once its null sets are identified. In this way, set functions may be interpreted as mappings between metric spaces, and their regularity can be formulated in terms of Lipschitz-type estimates. Second, countable additivity only involves unions of pairwise disjoint sets. Accordingly, it may be encoded by a partially defined binary operation, without requiring any linear structure on the codomain. From this perspective, the space of integrable functions associated with a measure plays, relative to the measurable sets, a role analogous to that of the Lipschitz-free space \cite{godefroy2015,weaverlipschitz} over a metric space. This makes it possible to extend classical factorization and representation results for vector measures to Lipschitz mappings that preserve disjoint unions.

A second line of antecedents, closer to the present paper from the algebraic point of view, is the theory of non-scalar-valued set functions. Sion developed an extension theory for outer measures  and measures with values in topological groups and, more generally, in semigroups \cite{sion1969outer,sion1973semigroup}. This was followed by several works on group-valued and semigroup-valued measures, where the main problem was usually to decide when a finitely or countably additive set function defined on a ring, a semiring, or a Boolean ring admits an additive extension to a larger $\sigma$-structure. In this direction, Herer obtained Sion-type extension results by means of a topology generated by the measure itself \cite{herer1976extension}, and Oberle studied extensions of measures with values in complete topological groups, relating the theory to vector measures and to Rickart-type boundedness conditions \cite{oberle1981extensions}. The uniform semigroup-valued framework of Fox and Morales further clarified this point of view, since their work treats additive set functions with values in complete Hausdorff uniform commutative semigroups and unifies, in an extension-theoretic setting, the classical Hahn--Carath\'eodory theorem, Sion's theorem and results of Weber \cite{foxmorales1983uniform}. Weber's work on topological Boolean rings, $s$-bounded contents, compactness theorems and Fr\'echet-Nikod\'ym topologies provided a systematic topological language for group-valued contents and measures \cite{weber1984sbounded,weber1984topological,weber1986compactness,weber2002fn}.

These works are related to our approach in that they replace scalar additivity by additivity with values in a non-scalar algebraic object. However, the emphasis is different. The classical group- and semigroup-valued theories are mainly concerned with extension, regularity, exhaustivity, $s$-boundedness, compactness or Vitali--Hahn--Saks type phenomena. In contrast, in the present paper the set function is already defined on a $\sigma$-algebra, and the main issue is not extension but the construction of a genuinely metric framework in which additivity over disjoint unions is encoded by a partial algebraic operation. Thus, the codomains are not assumed to be linear spaces, locally convex spaces, or even groups. The only algebraic structure involved is a partial operation that encodes disjoint unions. The central point is therefore to understand such set functions as Lipschitz maps defined on the $\sigma$-algebra endowed with its canonical metric structure that preserve disjoint unions.

There is also a parallel literature in which partial addition is intrinsic to the domain or to the logic of events. Partial commutative monoids and effect algebras appear naturally in algebraic quantum logic and categorical probability, where the partial operation models the addition of compatible or orthogonal events \cite{jacobs2018probability, jacobs2012coreflections,staton2018effect}. Group-valued measures have also been considered on orthoalgebras and effect algebras, as in the decomposition theorems of De Lucia and Morales and the convergence results of Garc\'ia Mazar\'io \cite{delucia1998decomposition,garciamazario2001convergence}; related topological lattice-group-valued and $\ell$-group-valued decompositions were developed in \cite{barbieri2012decomposition, morales2000first}, and variation for group-valued measures was studied by Lipecki \cite{lipecki2006variation}. These theories again show that measure-theoretic additivity can be transported beyond scalar or Banach-space values. Nevertheless, they usually modify the event structure itself, replacing the measurable $\sigma$-algebra by an orthoalgebra, effect algebra or lattice-like structure. Our construction keeps the classical measurable space as starting point and moves the nonlinearity to the codomain.

Finally, multiplicative set functions provide a particularly transparent motivation for the present formalism. Millington's work on group-valued products and later Riesz-type representation theory for uniform commutative monoids already indicates that integration and representation theory can be formulated for monoid-valued objects \cite{millington1975products,millington2007riesz}. More recently, Rocha constructed a measure on the positive real axis that transforms disjoint unions into products \cite{rocha2021multiplicative}. Set-valued measures, where addition is typically understood through Minkowski addition, give another classical source of nonlinear examples. Rupp's Riesz representation theorem for additive and $\sigma$-additive set-valued measures is relevant in this direction \cite{rupp1979riesz}. The present paper can be seen as a metric and Lipschitz-oriented continuation of these ideas: such set functions are treated through partial operations on their codomains, and their additive structure is recovered through linearizing representations, such as the logarithm for multiplicative set functions or support functions for set-valued measures.

The paper is structured as follows. Section~2 recalls the basic material on vector measures, Lipschitz maps, Lipschitz-free spaces and partial commutative monoids, and introduces metric measures. Section~3 develops the Fr\'echet--Nikod\'ym type metrics associated with scalar and vector measures, leading to factorization results for metric measures. Section~4 shows that metric measures can be described intrinsically, by means of a partial operation induced on their codomain, without reference to any Banach-space representation, and characterizes those that admit integral representations with respect to a scalar measure. Finally, Section~5 illustrates the framework with multiplicative set functions and set-valued measures defined by Aumann integrals.

\section{Preliminaries}\label{sec:preliminaries}
In this section we collect the background material used throughout the paper and fix the corresponding notation. In particular, the paper combines three different frameworks. Vector measures and their spaces of integrable functions provide the linear model that we aim to generalize. Specifically, the semivariation of a vector measure will be the source of the metric structures on $\sigma$-algebras constructed in Section 3. 
Lipschitz maps and Lipschitz-free spaces provide the standard mechanism for linearizing metric objects, and they motivate the factorization results of Section 3. Partial commutative monoids (PCMs), a well-established algebraic structure \cite{jacobs2018probability, jacobs2012coreflections, staton2018effect}, encode additivity over disjoint unions without assuming any linear or group structure on the range. This is what allows us to formulate measure-theoretic notions for set functions taking values in a metric space. At the end of the section we combine these frameworks to give a first, representation-based definition of metric measure. Throughout the paper we use standard Banach space notation and results; see for example \cite{megginson2012banach}.

\subsection{Vector measures}\label{sec:vector-measures}
Let $\Omega$ be a non-empty set, $\Sigma$ a $\sigma$-algebra of subsets of $\Omega$, and $X$ a Banach space. A (countably additive) vector measure is a set function $\nu:\Sigma \to X$ such that
 \[
    \nu\left(\bigcup_{i=1}^\infty A_i\right)=\lim_n\sum_{i=1}^n \nu\left(A_i\right)
 \]
for every sequence $(A_i)_i$ of pairwise disjoint sets in $\Sigma$, where the series converges in the norm of $X$. In particular, $\nu(\emptyset)=0$ and $\nu$ is finitely additive. We refer the reader to \cite[Ch.I, II]{diestelmeasures} for the basic theory of vector measures. 

The variation of $\nu$ is the set function $|\nu| \colon \Sigma \to  [0, \infty]$ given by
$$
|\nu|(A)= \sup \sum_{i=1}^n \|\nu(A_i \cap A)\|,
$$
where the supremum is taken over all finite partitions $A_1,...,A_n\in\Sigma$ of $\Omega$. The same definition applies for scalar measures. We say that $\nu$ has bounded variation if $|\nu|(\Omega) < \infty$.

The variation of a vector measure may be infinite. However, every vector measure has bounded range, and this implies that its semivariation, defined by
$$
\|\nu\|(A)= \sup_{x^* \in B_{X^*}} |\langle \nu, x^* \rangle|(A), \quad A \in \Sigma,
$$
is finite. Here $\langle \nu, x^*\rangle$ denotes the scalar measure $A \mapsto \langle \nu(A), x^*\rangle$. The semivariation is monotone and countably subadditive, and $\|\nu(A)\|\leq \|\nu\|(A) \leq |\nu|(A)$ for every $A\in\Sigma$.

Let $\eta$ be a finite positive measure on $\Sigma$. We say that $\nu$ is absolutely continuous with respect to $\eta$, and write $\nu\ll\eta$, if $\eta(A)=0$ implies $\|\nu\|(A)=0$. By Rybakov's theorem, for every vector measure $\nu$ there exists $x^*\in B_{X^*}$ such that $\nu \ll |\langle\nu, x^*\rangle|$. Such a measure $|\langle\nu, x^*\rangle|$ is called a Rybakov measure for $\nu$. Note that a set $A\in\Sigma$ is $\|\nu\|$-null if and only if it is $\eta$-null for some (equivalently, every) Rybakov measure $\eta$ for $\nu$.

A $\Sigma$-measurable function $f\colon\Omega\to \mathbb R$ is $\nu$-integrable if it is $|\langle\nu, x^*\rangle|$-integrable for every $x^*\in X^*$ and, for every $A\in\Sigma$, there exists an element $\int_Afd\nu \in X$ such that
\[
  \left\langle\int_Afd\nu, x^*\right\rangle = \int_A f d\langle\nu, x^*\rangle,  \quad \text{for all }x^*\in X^*.  
\]
Identifying functions that coincide $\|\nu\|$-almost everywhere, the space $L^1(\nu)$ of $\nu$-integrable functions, endowed with the norm
\[
  \|f\|_{L^1(\nu)} = \sup_{x^*\in B_{X^*}} \int_\Omega |f| d|\langle\nu, x^*\rangle|,  
\]
is an order continuous Banach function space in which the simple functions are dense. The integration map $I_\nu : L^1(\nu) \to X$, defined by $I_\nu(f) = \int_\Omega f d\nu$, is linear and continuous with $\|I_\nu\|\le 1$. Moreover, $\|\chi_A\|_{L^1(\nu)} = \|\nu\|(A)$ and $I_\nu(\chi_A) = \nu(A)$ for every $A\in\Sigma$. 

A Banach space $X$ has the Radon–Nikodým property (RNP) if, for every finite measure space $(\Omega, \Sigma, \mu)$ and every vector measure $\nu\colon\Sigma\to X$ of bounded variation with $\nu\ll\mu$, there exists a Bochner integrable function $g\colon\Omega\to X$ such that
\[
  \nu(A) = \int_A g d\mu, \quad \text{for all } A\in\Sigma.  
\]

The existence of such integral representations is the property whose metric counterpart motivates the present paper. Some related approaches have recently been considered in different contexts. The paper \cite{Aliaga2024} studies elements of Lipschitz-free spaces that can be represented as convex integrals of molecules, and \cite{Dahia2021} studies Lipschitz operators admitting integral representations with respect to vector measures. In both cases the objects under study take values in, or act on, linear spaces. In contrast, in the present paper no linear structure is assumed on the range of the set function. Whether a metric-valued set function can be represented by a vector measure is part of what has to be analyzed, and additivity is encoded by a partial operation on the range.

\subsection{Metric spaces and Lipschitz maps}
Let us recall now some fundamental definitions and results on Lipschitz functions over metric spaces. For a comprehensive treatment of Lipschitz functions, the reader is referred to \cite{cobzaslipschitz}.

Consider a pointed metric space $(M,d,0_M)$, where $0_M \in M$ is a fixed distinguished point,  and a Banach space $(X,\|\cdot\|_X).$ A mapping $\varphi\colon M\to X$ is Lipschitz if there exists a constant $L\geq0$ such that the inequality 
$$
\|\varphi(x)-\varphi(y)\|_X\leq L d(x,y)
$$
holds for every pair $x,y\in M$. The infimum of such constants $L$ is denoted by $\|\varphi\|_{Lip}$ or $\mathrm{Lip}(\varphi)$, and it is known as the Lipschitz constant of $\varphi$. It defines a seminorm in the space of Lipschitz functions from $M$ to $X$, which we write as $\mathrm{Lip}(M,X)$.

A map $\varphi\colon M\to X$ is a biLipschitz embedding if there are constants $0<c\le C$ such that
\[
    cd(x,y)\le \|\varphi(x)-\varphi(y)\|_X\le C d(x,y), \quad \text{for all }x,y\in M.
\]
In this case, $\varphi$ is injective, $\|\varphi\|_{Lip}\le C$, and the inverse map $\varphi^{-1}\colon\varphi(M)\to M$ satisfies $\|\varphi^{-1}\|_{Lip}\le 1/c$.

Consider now the space 
$$
\mathrm{Lip}_0(M,X)=\{\varphi\in\text{Lip}(M, X):\varphi(0_M)=0\}.
$$ 
The Lipschitz seminorm $\|\cdot\|_{Lip}$ is a norm for this space. Under this norm, $\mathrm{Lip}_0(M,X)$ is a Banach space. In the scalar case, the space $\mathrm{Lip}_0(M):=\mathrm{Lip}_0(M,\mathbb R)$ plays the role of a dual space for $M$. This is a relevant tool for linearization of metric spaces and Lipschitz maps.

Another fundamental linearization instrument is given by the so called Lipschitz-free space associated with a metric space \cite{godefroy2015}.
In order to construct it, we define for each $x\in M$ the evaluation functional $\delta_x\colon \mathrm{Lip}_0(M)\to\mathbb R$ given by $\delta_x(f):=f(x)$. The set of all such evaluation functionals is contained within the dual space $\mathrm{Lip}_0(M)^*$ due to the linearity and continuity of the operators $\delta_x$. By considering the canonical dual norm on $\mathrm{Lip}_0(M)^*$, we define the Lipschitz-free space of $M$, denoted $\mathcal F(M)$, as the closure of the finite linear combinations of such evaluation functionals:
\[
    \mathcal F(M):=\overline{\operatorname{span}}\{\delta_x\colon x\in M\}.
\]
The induced norm on $\mathcal F(M)$, denoted by $\|\cdot\|_\mathcal F$, is given by  duality as
\[
    \|m\|_\mathcal F=\sup\left\{|\langle m,\varphi\rangle|:\varphi\in \mathrm{Lip}_0(M), \|\varphi\|_{Lip}\leq 1\right\}, \quad   m\in\mathcal F(M).
\]

Within this framework, $(\mathcal F(M),\|\cdot\|_{\mathcal F })$ is a Banach space where the identity $d(x,y)=\|\delta_x-\delta_y\|_\mathcal F$ holds for all $x,y\in M$
Consequently, the mapping $\delta\colon M\to\mathcal F(M)$ defined by $\delta(x):=\delta_x$
provides an isometric embedding of the metric space $M$ into the Banach space $\mathcal F(M)$. As a fundamental result regarding the free space, it is established that for each pointed metric space $M$, the predual of the space of real Lipschitz functions with $\varphi(0)=0$ is precisely the Lipschitz-free space, yielding the isometric isomorphism $\mathcal F(M)^*\cong\mathrm{Lip}_0(M)$.

We finally recall the following fundamental linearization property of the Lipschitz-free space, known as the Universal Property of Lipschitz-free spaces \cite[Thm.~3.6]{weaverlipschitz}.

\begin{theorem}\label{thm:universal}
    For every Banach space $X$ and every Lipschitz map $\varphi\colon M\to X$ with $\varphi(0_M)=0$ there exists a unique bounded linear operator $T_\varphi\colon\mathcal F(M)\to X$ such that $T_\varphi\circ\delta=\varphi$, and $\|T_\varphi\|=\|\varphi\|_{Lip}$.
\end{theorem}

A complete study of the free space can be found in \cite{weaverlipschitz}.

\subsection{Partial Commutative Monoids}\label{sec:PCM}
The algebraic structure of a $\sigma$-algebra under disjoint unions is captured by the notion of a Partial Commutative Monoid, in which the sum of two elements is only defined for certain pairs (this is the reason for the word partial). We first recall the purely algebraic notion following \cite{jacobs2012coreflections}, and then introduce its metric version.

\begin{definition}\label{def:PCM}
    A Partial Commutative Monoid (PCM) is a quadruple $(M,\perp,\oplus,0)$ where $M$ is a set, $0\in M$, $\perp\subseteq M\times M$ is a relation (we write $x\perp y$ when $(x,y)\in\perp$), and $\oplus\colon\perp\to M$ is a map such that for all $x,y,z\in M$ it hold
    \begin{enumerate}
        \item[(P1)] $0\perp x$ and $0\oplus x=x$,
        \item[(P2)] if $x\perp y$ then $y\perp x$ and $x\oplus y=y\oplus x$,
        \item[(P3)] if $x\perp y$ and $(x\oplus y)\perp z$, then $y\perp z$, $x\perp(y\oplus z)$, and $(x\oplus y)\oplus z=x\oplus(y\oplus z)$.
        
    \end{enumerate}
    When no confusion can arise we simply write $(M, \oplus, 0)$. Note that, if $\perp= M\times M$, then $M$ is a commutative monoid.
\end{definition}

\begin{example}\label{ex:sigma-pcm}
    Let $\Omega$ be a non-empty set and let $\Sigma$ be a $\sigma$-algebra of subsets of $\Omega$. Consider
     \[
        \perp=\{(A,B)\in\Sigma\times\Sigma\colon A\cap B=\emptyset\},
     \]
     and
     \[
        A\oplus B=A\cup B, \quad \text{for all }A,B \in\perp.
     \]
     Then, $(\Sigma,\perp,\cup,\emptyset)$ is a PCM.
\end{example}

A map $\varphi\colon N\to M$ between PCMs $(N,\perp_N,\boxplus, 0_N)$ and $(M,\perp_M,\oplus, 0_M)$ is a PCM homomorphism if $\varphi(0_N)=0_M$ and, whenever $x\perp_N y$, we have $\varphi(x)\perp_M \varphi(y)$ and $\varphi(x\boxplus y)=\varphi(x)\oplus\varphi(y)$.

\begin{definition}
\label{def:complete-metric-pcm}
We say that $(M,\perp,\oplus,0,d)$ is a metric PCM if $(M,\perp,\oplus,0)$ is a PCM and $d$ is a metric such that
\begin{enumerate}
    \item[(P4)] $\perp$ is closed in $M\times M$ and $\oplus\colon\perp\to M$ is continuous.
\end{enumerate}
Equivalently, whenever $x_n\to x$ and $y_n\to y$ in $M$ with $x_n\perp y_n$ for all $n$, we have $x\perp y$ and $x_n\oplus y_n\to x\oplus y$. A metric PCM is complete if $(M, d)$ is a complete metric space.
\end{definition}

Observe that, in a metric PCM, countable sums can be defined as limits of finite ones.

\begin{definition}
    Let $(M,\oplus, 0, d)$ be a metric PCM. A sequence $(x_i)_i$ in $M$ is summable if, for every $n$, the finite sum $s_n=x_1\oplus\ldots\oplus x_n$ is defined and the sequence $(s_n)$ converges in $(M,d)$\footnote{Finite sums are defined by recursion in the standard way: for $x_1, \dots, x_n \in U$, the sum $s_n$ of the first $n$ elements is given by $s_1 = x_1$ and $s_n = s_{n-1} \oplus x_n$ for $n \ge 2$.} . In this case we write $\oplus_{i=1}^\infty x_i:=\lim_n s_n$. A PCM homomorphism $\varphi\colon N\to M$ between metric PCMs is $\sigma$-additive if, for every summable sequence $(x_i)_i$ in $N$, the sequence $(\varphi(x_i))_i$ is summable in $M$ and
    \[
        \varphi\left(\bigoplus_{i=1}^\infty x_i\right)=\bigoplus_{i=1}^\infty\varphi(x_i).
    \]
\end{definition}

\begin{lemma}\label{lem:sigma-additive}
    Every continuous PCM homomorphism between metric PCMs is $\sigma$-additive. In particular, this holds for every Lipschitz PCM homomorphism.
\end{lemma}

The next definition gives the representation-based notion of metric measure that will be used throughout the paper. It is motivated by the classical fact that many non-scalar-valued set functions can be studied through suitable linear or topological representations. The reader can find similar definitions for set functions with values in other structures with an internal operation, such as abelian groups or semigroups, in the classical papers cited in the Introduction (see, for example, \cite{herer1976extension,oberle1981extensions,sion1973semigroup}).

\begin{definition}\label{def:metric-measure}
Let $(\Omega,\Sigma)$ be a measurable space and let $(M,d,0_M)$ be a complete pointed metric space. We say that a set function $m:\Sigma\longrightarrow M$ with $m(\emptyset)=0_M$ is  a {metric measure} if there exist a Banach space $X$, a countably additive vector measure $\nu:\Sigma\longrightarrow X$, and a biLipschitz embedding $\iota:M\hookrightarrow X$ such that
\[
\nu=\iota\circ m.
\]
In this case, we say that $\nu$ is a vector-measure representation of $m$.
\end{definition}

\begin{remark}\label{rem:range}
No algebraic operation is assumed on $M$, and $\iota$ is not required to preserve any structure. The only algebraic requirement in Definition \ref{def:metric-measure} is the countable additivity of $\iota\circ m$. Note also that $\iota(0_M) = \iota(m(\emptyset)) = \nu(\emptyset) = 0$.

On the other hand, the biLipschitz condition is only relevant on the range of the set function. More precisely, suppose that $m\colon\Sigma\to M$ with $m(\emptyset)=0_M$ and that $\iota\colon m(\Sigma)\to X$ is a biLipschitz map, with constants $0<c\le C$, such that $\iota\circ m$ is a vector measure. Let $M_0$ be the closure of $m(\Sigma)$ in $M$, which is complete. Since $\iota$ is uniformly continuous and $X$ is complete, $\iota$ extends uniquely to a continuous map $\tilde\iota\colon M_0\to X$. The inequalities $cd(x,y)\le \|\tilde\iota(x)-\tilde\iota(y)\|\le Cd(x,y)$ hold on the dense subset $m(\Sigma)\times m(\Sigma)$ of $M_0\times M_0$, hence they hold on $M_0\times M_0$. Therefore, $m$ regarded as a map into $M_0$ is a metric measure. Consequently, replacing $M$ by $M_0$ if necessary, there is no loss of generality in assuming that $\iota$ is defined and biLipschitz on the whole range space.
\end{remark}

\section{Metric PCM realizations of measurable spaces and factorization of metric measures} \label{pcm}

Definition \ref{def:metric-measure} describes a metric measure through an external object: a vector measure in some Banach space. Our aim is to show that metric measures also have an intrinsic structure, combining metric and algebraic elements, which does not depend on that representation. The first step is to describe the domain of a measure in these terms. A $\sigma$-algebra is a PCM under disjoint unions (Example \ref{ex:sigma-pcm}), but it carries no natural metric. A measure, however, induces both a metric and a PCM structure on the quotient of $\Sigma$ by its null sets, and these two structures are compatible in the sense of Definition~\ref{def:complete-metric-pcm}. The following definition isolates the properties of this quotient that will be used throughout the paper.

\begin{definition}
    A metric PCM realization of $\Sigma$ is a pair $(U,q)$, where $(U, \perp_U, \oplus, 0_U, d_U)$ is a complete metric PCM and $q\colon\Sigma\to U$ is a surjective map, called the quotient map, such that
    \begin{enumerate}
        \item[(R1)] $q$ is a PCM homomorphism, that is, $q(\varnothing)=0_U$ and, whenever $A\cap B=\varnothing$, we have $q(A) \perp_U q(B)$ and $q(A \cup B) = q(A) \oplus q(B)$;
        \item[(R2)] for every sequence $(A_n)_n$ of pairwise disjoint sets in $\Sigma$, the sequence $(q(A_n))_n$ is summable in $U$ and $\oplus_{n=1}^\infty q(A_n)=q(\cup_{n=1}^\infty A_n)$.
    \end{enumerate}
    By (R1) we get $q(A_1)\oplus\ldots\oplus q(A_n)=q(A_1\cup\ldots\cup A_n)$ for pairwise disjoint sets. Hence, in the presence of (R1), condition (R2) is equivalent to $d_U(q(\cup_{i=1}^n A_i),q(\cup_{i=1}^\infty A_i))\to0$ as $n\to\infty$. 
\end{definition}

In this section we show that every scalar or vector measure on $(\Omega,\Sigma)$ provides, in a canonical way, a metric PCM realization of $\Sigma$, and that every metric measure factors through it. We begin by recalling the classical scalar construction, which will serve as a reference for the subsequent development.

Let $(\Omega,\Sigma,\mu)$ be a finite measure space. For $A,B\in\Sigma$ recall that we write $A\Delta B$ for the symmetric difference. We consider the equivalence relation $A\sim_\mu B$ if and only if $\mu(A\Delta B)=0$, and the associated measure algebra $\mathfrak{A}_\mu := \Sigma/\sim_\mu$ (see \cite{FremlinMT3,HalmosMeasureTheory}). We write $[A]$ for the class of $A\in\Sigma$.

\begin{definition}\label{def:FN-scalar}
    The Fr\'echet–Nikod\'ym metric on $\mathfrak{A}_\mu$ is defined by
    \[
        d_\mu([A],[B]):=\mu(A\Delta B).
    \]
\end{definition}

\begin{proposition}\label{prop:FNmetric}
    Let $(\Omega,\Sigma,\mu)$ be a finite measure space. Then,
    \begin{enumerate}
        \item[(a)] $d_\mu$ is a well-defined metric on $\mathfrak{A}_\mu$;
        \item[(b)] $(\mathfrak{A}_\mu,d_\mu)$ is a complete metric space.
    \end{enumerate}
\end{proposition}

\begin{proof}
    First note that, if $A\sim_\mu A'$ and $B\sim_\mu B'$, then
    \[
        A'\Delta B'\subseteq (A'\Delta A)\cup (A\Delta B)\cup (B\Delta B').
    \]
    Therefore, by the subadditivity and monotonicity of the measure $\mu$, we obtain $\mu(A'\Delta B')\le \mu(A\Delta B)$. By symmetry the equality holds, and $d_\mu$ is well defined. By definition $d_\mu([A], [B]) = 0$ if and only if $[A]=[B]$, and $d_\mu$ is symmetric. The triangle inequality follows from $A\Delta C\subseteq (A\Delta B)\cup(B\Delta C)$  and the subadditivity of $\mu$. This proves (a).

    Furthermore, observe that $\|\chi_A-\chi_B\|_{L^1(\mu)}=\mu(A\Delta B)$. Let $([A_n])_n$ be a Cauchy sequence in $(\mathfrak{A}_\mu,d_\mu)$. Then $(\chi_{A_n})_n$ is a Cauchy sequence in $L^1(\mu)$, so it converges to some $f\in L^1(\mu)$. Consequently, there exists a subsequence $(\chi_{A_{n_k}})_k$ converging to $f$ pointwise $\mu$-almost everywhere. Since $\chi_{A_{n_k}}(x) \in \{0, 1\}$ for all $x \in \Omega$ and all $k$, it follows that $f(x) \in \{0, 1\}$ for $\mu$-almost every $x \in \Omega$. Therefore, for $A=\{\omega\in\Omega\colon f(\omega)=1\}$ we get $f=\chi_A$ for $\mu$-almost everywhere. Hence,
    \[
        d_\mu([A_n],[A])=\mu(A_n\Delta A)=\|\chi_{A_n}-\chi_A\|_{L^1(\mu)}=\|\chi_{A_n}-f\|_{L^1(\mu)}\longrightarrow 0.
    \]
    That is, $[A_n]$ converges to $[A]$ in $(\mathfrak{A}_\mu, d_\mu)$, showing that $(\mathfrak{A}_\mu, d_\mu)$ is complete and proving (b).
\end{proof}

\subsection{The  Fr\'echet-Nikod\'ym metric for vector measures and factorizations for metric measures}

Let $\nu\colon \Sigma \to X$ be a vector measure. To define a metric on $\Sigma$ associated with $\nu$, we replace $\mu(A\Delta B)$ in Definition \ref{def:FN-scalar} by $\|\nu\|(A\Delta B)$. Although $\|\nu\|$ is not additive in general, its monotonicity and countable subadditivity suffice to induce a metric on the quotient of $\Sigma$ by the $\nu$-null sets. We say that $A\in\Sigma$ is $\nu$-null if $\|\nu\|(A)=0$, and we write $A\sim_\nu B$ if $A\Delta B$ is $\nu$-null. Recall from Section \ref{sec:vector-measures} that the $\nu$-null sets are exactly the $\eta$-null sets of any Rybakov measure $\eta$ for $\nu$. In particular, $\sim_\nu$ coincides with $\sim_\eta$.

In this subsection we first show that this metric space is complete, by comparing it with the measure algebra of a Rybakov measure. Then we endow it with the PCM structure induced by disjoint unions, which makes it a metric PCM realization of $\Sigma$. Finally, we use this realization to factorize vector measures and metric measures.


\begin{definition}\label{def:FN-vector}
    Let $\nu\colon\Sigma\to X$ be a vector measure. We write $\mathfrak A_\nu:=\Sigma/\sim_\nu$, denote by $[A]$ the class of $A\in\Sigma$ and by $q_\nu\colon\Sigma\to\mathfrak A_\nu$ the quotient map $q_\nu(A)=[A]$.
    
    The \emph{Fr\'echet--Nikod\'ym metric} of $\nu$ is
    \[
    d_\nu([A],[B]):=\|\nu\|(A\Delta B),\qquad A,B\in\Sigma.
    \]
\end{definition}

If $\mu$ is a finite positive measure, regarded as a vector measure with values in $\mathbb R$, then $\|\mu\|=\mu$. Therefore, for $\nu=\mu$, Definition \ref{def:FN-vector} gives exactly the space $\mathfrak{A}_\mu$ and the metric $d_\mu$ of Definition \ref{def:FN-scalar}.

\begin{proposition}\label{prop:FN-vector}
    Let $\nu\colon\Sigma\to X$ be a vector measure and let $\eta$ be a Rybakov measure for $\nu$. Then:
    \begin{enumerate}
        \item[(a)] $d_\nu$ is a well-defined metric on $\mathfrak A_\nu$;
        \item[(b)] $d_\eta\le d_\nu$, and for every $\varepsilon>0$ there is $\delta>0$ such that $d_\nu([A],[B])<\varepsilon$ whenever $d_\eta([A],[B])<\delta$. That is, $d_\nu$ and $d_\eta$ are uniformly equivalent;
        \item[(c)] $(\mathfrak A_\nu,d_\nu)$ is complete.
    \end{enumerate}
\end{proposition}

\begin{proof}
    To prove (a) recall that semivariation $\|\nu\|$ is monotone and subadditive. Hence the proof of Proposition \ref{prop:FNmetric} (a) applies replacing $\mu$ by $\|\nu\|$.
 
    For (b) write $\eta=|\langle\nu,x^*\rangle|$ with $x^*\in B_{X^*}$. By the definition of the semivariation, $\eta(E)\le\|\nu\|(E)$ for every $E\in\Sigma$, and taking $E=A\Delta B$ gives $d_\eta\le d_\nu$. Note that $\mathfrak A_\eta=\mathfrak A_\nu$ as sets, since $\eta$ and $\|\nu\|$ have the same null sets. Since $\nu\ll\eta$, Pettis' theorem \cite[Thm. I.2.1]{diestelmeasures} provides, for every $\varepsilon>0$, some $\delta>0$ such that $\|\nu\|(E)<\varepsilon$ whenever $\eta(E)<\delta$. Applying this to $E=A\Delta B$ gives the claim.
 
    Finally, let $([A_n])_n$ be a Cauchy sequence in $(\mathfrak A_\nu,d_\nu)$. By (b) it is a Cauchy sequence in $(\mathfrak A_\eta,d_\eta)$, so it converges in $d_\eta$ to some $[A]$ by Proposition \ref{prop:FNmetric}(b). By the uniform equivalence in (b), it also converges to $[A]$ in $d_\nu$. This proves (c).
\end{proof}
 
We now endow $\mathfrak A_\nu$ with the PCM structure induced by disjoint unions.
 
\begin{proposition}\label{prop:realization-vector}
    Let $\nu\colon\Sigma\to X$ be a vector measure. For $[A],[B]\in\mathfrak A_\nu$ define $[A]\perp_\nu[B]$ if and only if $A\cap B$ is $\nu$-null. In that case, define $[A]\oplus_\nu[B]:=[A\cup B]$. Then:
    \begin{enumerate}
        \item[(a)] $(\mathfrak A_\nu,\perp_\nu,\oplus_\nu,[\varnothing],d_\nu)$ is a
        complete metric PCM, and $(\mathfrak A_\nu,q_\nu)$ is a metric PCM realization of $\Sigma$;
        \item[(b)] the map $[\nu]\colon\mathfrak A_\nu\to X$ defined by $[\nu]([A]):=\nu(A)$ is a
        well-defined PCM homomorphism into $(X,+,0)$. Furthermore, it is $1$-Lipschitz:
        \[
            \|\nu(A)-\nu(B)\|\le\|\nu\|(A\Delta B),\qquad A,B\in\Sigma .
        \]
    \end{enumerate}
\end{proposition}
 
\begin{proof}
    We first check that $\perp_\nu$ and $\oplus_\nu$ do not depend on the representatives. Let $A\sim_\nu A'$ and $B\sim_\nu B'$. Since
    \[
    A'\cap B'\subseteq(A\cap B)\cup(A\Delta A')\cup(B\Delta B'),
    \]
    the monotonicity and subadditivity of $\|\nu\|$ show that $A'\cap B'$ is $\nu$-null whenever $A\cap B$ is. Similarly, $(A\cup B)\Delta(A'\cup B')\subseteq(A\Delta A')\cup(B\Delta B')$, so $[A\cup B]=[A'\cup B']$.
 
    Axioms (P1) and (P2) are immediate. For (P3), assume that $A\cap B$ and $(A\cup B)\cap C$ are $\nu$-null. Since $B\cap C\subseteq(A\cup B)\cap C$, the set $B\cap C$ is $\nu$-null, so $[B]\perp_\nu[C]$. Moreover, $A\cap(B\cup C)\subseteq(A\cap B)\cup\big((A\cup B)\cap C\big)$ is $\nu$-null, so $[A]\perp_\nu[B\cup C]$, and both $([A]\oplus_\nu[B])\oplus_\nu[C]$ and $[A]\oplus_\nu([B]\oplus_\nu[C])$ are equal to $[A\cup B\cup C]$.
 
    For (P4), let $[A_n]\to[A]$ and $[B_n]\to[B]$ in $(\mathfrak A_\nu,d_\nu)$ with $[A_n]\perp_\nu[B_n]$ for every $n$. Since $A\cap B\subseteq(A\Delta A_n)\cup(B\Delta B_n)\cup(A_n\cap B_n)$ and $A_n\cap B_n$ is $\nu$-null, note that
    \[
        \|\nu\|(A\cap B)\le d_\nu([A_n],[A])+d_\nu([B_n],[B])\longrightarrow0,
    \]
    so $[A]\perp_\nu[B]$. Moreover, $(A_n\cup B_n)\Delta(A\cup B)\subseteq(A_n\Delta A)\cup(B_n\Delta B)$ gives
    \[
        d_\nu\big([A_n]\oplus_\nu[B_n],[A]\oplus_\nu[B]\big) \le d_\nu([A_n],[A])+d_\nu([B_n],[B])\longrightarrow0 .
    \]
    Completeness is Proposition \ref{prop:FN-vector}(c).
 
    On the other hand, the map $q_\nu$ is clearly surjective, and it satisfies (R1) by definition of $\perp_\nu$ and $\oplus_\nu$. For (R2), let $(A_i)_i$ be pairwise disjoint sets in $\Sigma$, and write $U_n:=A_1\cup\dots\cup A_n$ and $U:=\bigcup_{i=1}^\infty A_i$. By (R1), $q_\nu(A_1)\oplus_\nu\dots\oplus_\nu q_\nu(A_n)=[U_n]$, and
    \[
        d_\nu([U_n],[U])=\|\nu\|(U\setminus U_n).
    \]
    If $\eta$ is a Rybakov measure for $\nu$, then $\eta(U\setminus U_n)\to0$ by the countable additivity of $\eta$, and hence $\|\nu\|(U\setminus U_n)\to0$ by Pettis' theorem, as in the proof of Proposition \ref{prop:FN-vector}(b).  Overall, we have proved (a).
 
    To prove (b) let $A,B\in\Sigma$ and $x^*\in B_{X^*}$. By finite additivity, $\langle\nu(A)-\nu(B),x^*\rangle=\langle\nu,x^*\rangle(A\setminus B)-\langle\nu,x^*\rangle(B\setminus A)$, and therefore
    \[
        |\langle\nu(A)-\nu(B),x^*\rangle|\le|\langle\nu,x^*\rangle|(A\setminus B)+|\langle\nu,x^*\rangle|(B\setminus A)=|\langle\nu,x^*\rangle|(A\Delta B) \le\|\nu\|(A\Delta B).
    \]
    Taking the supremum over $x^*\in B_{X^*}$ gives $\|\nu(A)-\nu(B)\|\le d_\nu([A],[B])$. In particular, $[\nu]$ is well defined and $1$-Lipschitz. Clearly $[\nu]([\varnothing])=0$. If $[A]\perp_\nu[B]$, then $\|\nu(A\cap B)\|\le\|\nu\|(A\cap B)=0$, and finite additivity gives $\nu(A\cup B)=\nu(A)+\nu(B)-\nu(A\cap B)=\nu(A)+\nu(B)$, that is, $[\nu]([A]\oplus_\nu[B])=[\nu]([A])+[\nu]([B])$.
\end{proof}

In particular, if $\mu$ is a finite positive measure, Proposition 3.6 applied to $\nu=\mu$ endows $\mathfrak A_\mu$ with the structure of a complete metric PCM, where $[A]\perp_\mu[B]$ if and only if $\mu(A\cap B)=0$, and $[A]\oplus_\mu[B]=[A\cup B]$.
 
\begin{corollary}\label{cor:factorization-vector}
The following statements hold:
\begin{enumerate}
    \item[(a)] Every vector measure $\nu\colon\Sigma\to X$ factors as
    $\nu=[\nu]\circ q_\nu$,
    \[
    \begin{tikzcd}
        (\Omega,\Sigma) \arrow[r,"\nu"] \arrow[d,"q_\nu"'] & X \\
        (\mathfrak A_\nu,\oplus_\nu,d_\nu) \arrow[ur,"{[\nu]}"'] &
    \end{tikzcd}
    \]
    where $(\mathfrak A_\nu,q_\nu)$ is the metric PCM realization of
    Proposition~\ref{prop:realization-vector} and $[\nu]$ is a $1$-Lipschitz PCM
    homomorphism.
    \item[(b)] Conversely, let $\nu\colon\Sigma\to X$ be a set function, and assume
    that $\nu=T\circ q$ for some metric PCM realization $(U,q)$ of $\Sigma$ and some
    continuous PCM homomorphism $T\colon U\to(X,+,0)$. Then $\nu$ is a vector
    measure.
\end{enumerate}
\end{corollary}
 
\begin{proof}
Note that (a) is a direct consequence of Proposition \ref{prop:realization-vector}. For (b), note that
$\nu(\varnothing)=T(q(\varnothing))=T(0_U)=0$. Let $(A_i)_i$ be pairwise disjoint
sets in $\Sigma$. By (R1) and the homomorphism property of $T$,
\[
    \sum_{i=1}^n\nu(A_i)=T\big(q(A_1)\oplus\dots\oplus q(A_n)\big)
    =T\Big(q\Big(\bigcup_{i=1}^nA_i\Big)\Big).
\]
By (R2), $q(\bigcup_{i=1}^nA_i)\to q(\bigcup_{i=1}^\infty A_i)$ in $U$, and by the
continuity of $T$ the right-hand side converges to
$T(q(\bigcup_{i=1}^\infty A_i))=\nu(\bigcup_{i=1}^\infty A_i)$.
\end{proof}
 

We now extend this factorization framework to the setting of metric measures. Recall that, by Theorem \ref{thm:universal}, any Lipschitz map $\psi\colon N\to X$ satisfying $\psi(0_N)=0$ admits a factorization of the form $\psi=T_\psi\circ\delta$, where $\delta\colon N\to\mathcal F(N)$ is an isometric embedding and $T_\psi$ is a linear operator. In the metric measure context, the space $L^1(\nu)$ is the analogue of $\mathcal F(N)$, while the integration operator $I_\nu$ plays the role corresponding to $T_\psi$.
 
\begin{theorem}\label{thm:factorization-metric}
Let $m\colon\Sigma\to M$ be a metric measure with vector-measure representation
$\nu=\iota\circ m$, where $\iota\colon M\to X$ is a biLipschitz embedding with
constants $0<c\le C$. Then:
\begin{enumerate}
    \item[(a)] there is a unique map $[m]\colon\mathfrak A_\nu\to M$ such that
    $m=[m]\circ q_\nu$, and $\|[m]\|_{Lip}\le1/c$;
    \item[(b)] the map $j\colon\mathfrak A_\nu\to L^1(\nu)$, $j([A]):=\chi_A$, is a
    well-defined isometric PCM homomorphism from
    $(\mathfrak A_\nu,\perp_\nu,\oplus_\nu,[\varnothing],d_\nu)$ into
    $(L^1(\nu),+,0)$;
    \item[(c)] $\iota\circ[m]=I_\nu\circ j=[\nu]$.
\end{enumerate}
In other words, the following diagram commutes:
\[
\begin{tikzcd}
    (\Omega,\Sigma) \arrow[rr,"m"] \arrow[d,"q_\nu"'] & & M \arrow[d,hook,"\iota"] \\
    (\mathfrak A_\nu,\oplus_\nu,d_\nu) \arrow[urr,"{[m]}"] \arrow[r,"j"'] & L^1(\nu) \arrow[r,"I_\nu"'] & X
\end{tikzcd}
\]
\end{theorem}
 
\begin{proof}
To prove (a) note that, if $q_\nu(A)=q_\nu(B)$, then $d_\nu([A],[B])=0$. Therefore, by Proposition \ref{prop:realization-vector}(b) we get $\nu(A)=\nu(B)$, that is, $\iota(m(A))=\iota(m(B))$. Since $\iota$ is injective, $m(A)=m(B)$. Hence $[m]([A]):=m(A)$ is well defined, and it is the only map with $m=[m]\circ q_\nu$ because $q_\nu$ is surjective. Moreover, by Proposition \ref{prop:realization-vector}(b) we obtain
\[
    d\big(m(A),m(B)\big)\le\frac1c\,\|\iota(m(A))-\iota(m(B))\| =\frac1c\,\|\nu(A)-\nu(B)\|\le\frac1c\,d_\nu([A],[B]).
\]
From this it follows that $\|[m]\|_{Lip}\le 1/c$.
 
Furthermore, for $A,B\in\Sigma$ we have $|\chi_A-\chi_B|=\chi_{A\Delta B}$, hence
\[
    \|\chi_A-\chi_B\|_{L^1(\nu)}=\|\chi_{A\Delta B}\|_{L^1(\nu)}=\|\nu\|(A\Delta B)
    =d_\nu([A],[B]).
\]
This shows that $j$ is well defined and isometric. Moreover, it is clear that
$j([\varnothing])=0$. Finally, if $[A]\perp_\nu[B]$, then $\chi_{A\cup B}$ and
$\chi_A+\chi_B$ differ only on the $\nu$-null set $A\cap B$, so they coincide in
$L^1(\nu)$. That is, $j([A]\oplus_\nu[B])=j([A])+j([B])$. This proves (b).
 
To prove (c) note that for every $A\in\Sigma$ it holds
\[
    I_\nu(j([A]))=I_\nu(\chi_A)=\nu(A)=\iota(m(A))=\iota([m]([A])).
\]
\end{proof}

Theorem \ref{thm:factorization-metric} only states an analogy between $L^1(\nu)$ and the free space. In the next subsection we show that, in the scalar case, this analogy is an exact identification.

\subsection{Linearization of the measure algebra through the free space}

Let $(\Omega,\Sigma,\mu)$ be a finite measure space. The free space $\mathcal F(\mathfrak A_\mu)$ linearizes the metric structure of $(\mathfrak A_\mu,d_\mu)$, but it ignores its partial operation. Indeed, if $A$ and $B$ are disjoint, then $\delta_{[A\cup B]}$ is in general different from $\delta_{[A]}+\delta_{[B]}$. We impose these relations by taking the quotient of $\mathcal F(\mathfrak A_\mu)$ by the closed subspace they generate, and we prove that this quotient is isometrically isomorphic to $L^1(\mu)$. As a consequence, $L^1(\mu)$ has a universal property for Lipschitz maps on $\mathfrak A_\mu$ that preserve disjoint unions, which will be the key tool to obtain integral representations of metric measures.
 
We begin by recalling several standard facts from Banach space theory and providing a description of the additive Lipschitz functions on $\mathfrak A_\mu$.

\begin{lemma}[{\cite[Thm.3.1.18]{megginson2012banach}}]\label{lem:adjoint}
    Let $E$ and $F$ be Banach spaces and $T\colon E\to F$ a linear and continuous map. Then, $T$ is an isometric isomorphism between $E$ and $F$ if and only if $T^*$ is an isometric isomorphism between $F^*$ and $E^*$.
\end{lemma}

\begin{lemma}[{\cite[Thm.1.10.17]{megginson2012banach}}]\label{lem:quotient-dual}
    Let $M$ be a closed subspace of a Banach space $X$. Then, $(X/M)^*$ is isometrically isomorphic to the annihilator of $M$:
    \[
        M^\perp:=\{x^*\in X^*\colon x^*(m)=0, \text{for all } m\in M\}.
    \]
    In particular, the action of $x^*\in M^\perp$ on $X/M$ is given by $x^*(x+M)=x^*(x)$ for all $x\in X$.
\end{lemma}

\begin{lemma}\label{lem:additive-lipschitz}
    Let $\tilde\varphi\colon\mathfrak A_\mu\to\mathbb R$ be a Lipschitz map, with Lipschitz constant $L$, such that
    \begin{equation}\label{eq:additive-classes}
        \tilde\varphi([A\cup B])=\tilde\varphi([A])+\tilde\varphi([B]) \quad\text{for all } A,B\in\Sigma \text{ with } A\cap B=\emptyset .
    \end{equation}
    Then the set function $\varphi\colon\Sigma\to\mathbb R$ defined by $\varphi(E):=\tilde\varphi([E])$ is a countably additive signed measure. Moreover, its variation satisfies $|\varphi|(E)\le L\mu(E)$ for every $E\in\Sigma$.
\end{lemma}

\begin{proof}
    By definition of $\varphi$ and \eqref{eq:additive-classes} we get
    $\varphi(A\cup B)=\varphi(A)+\varphi(B)$ for all disjoint $A,B\in\Sigma$. It follows that $\varphi$ is finitely additive on $\Sigma$ over disjoint sets. Moreover, the additivity of $\varphi$ yields $\varphi(\varnothing)=0$. From this and the Lipschitz condition of $\tilde\varphi$ we get
    \begin{equation}\label{eq:abs-lip-bound}
        |\varphi(E)|=|\tilde\varphi([E])-\tilde\varphi([\varnothing])| \le L\,d_\mu([E],[\varnothing])=L\,\mu(E),
    \end{equation}
    for all $E\in\Sigma$. 
    
    Let $(E_i)_i$ be a sequence of pairwise disjoint sets in $\Sigma$, and let
    $n\in\mathbb N$. Since $E_1,\dots,E_n,\cup_{i>n}E_i$ are pairwise disjoint
    and their union is $\cup_{i=1}^\infty E_i$, finite additivity and
    \eqref{eq:abs-lip-bound} give
    \[
        \Big|\varphi\Big(\bigcup_{i=1}^\infty E_i\Big)-\sum_{i=1}^n\varphi(E_i)\Big|
        =\Big|\varphi\Big(\bigcup_{i>n}E_i\Big)\Big|
        \le L\,\mu\Big(\bigcup_{i>n}E_i\Big).
    \]
    The right-hand side tends to $0$ as $n\to\infty$, since $\mu$ is a finite scalar measure. Therefore $\varphi$ is countably additive.

    Finally, let $E\in\Sigma$ and let $E_1,\dots,E_n\in\Sigma$ be a partition of
    $E$. By \eqref{eq:abs-lip-bound} and the additivity of $\mu$ it follows that
    \[
        \sum_{i=1}^n|\varphi(E_i)|\le L\sum_{i=1}^n\mu(E_i)=L\,\mu(E).
    \]
    Taking the supremum over all such partitions gives $|\varphi|(E)\le L\mu(E)$.
\end{proof}

\begin{theorem}\label{thm:free-quotient}
    Let $\mathcal N$ be the closed linear subspace of $\mathcal F(\mathfrak A_\mu)$
    spanned by
    \[
        \delta_{[A\cup B]}-\delta_{[A]}-\delta_{[B]},\qquad A,B\in\Sigma,\ A\cap B=\varnothing .
    \]
    Then there exists an isometric isomorphism
    $\widetilde T\colon\mathcal F(\mathfrak A_\mu)/\mathcal N\to L^1(\mu)$ such that
    $\widetilde T(\delta_{[A]}+\mathcal N)=\chi_A$ for all $A\in\Sigma$.
\end{theorem}
 
\begin{proof}
     Consider the map $j\colon\mathfrak A_\mu\to L^1(\mu)$ defined by $j([A])=\chi_A$. Note that it is well-defined and an isometry, since $\|\chi_A-\chi_B\|_{L^1(\mu)}=\mu(A\Delta B)=d_\mu([A],[B])$. Moreover, $j([\varnothing])=0$ hence $j\in\mathrm{Lip}_0(\mathfrak A_\mu, L^1(\mu))$ with $\|j\|_{Lip}=1$. By the universal property of the free space (Theorem \ref{thm:universal}) there exists a bounded linear operator $T\colon\mathcal F(\mathfrak A_\mu)\to L^1(\mu)$ such that $\|T\|=\|j\|_{Lip}=1$, and $T(\delta_{[A]})=\chi_A$ for all $A\in\Sigma$. In particular, for disjoint $A,B$ it holds
    \[
        T\big(\delta_{[A\cup B]}-\delta_{[A]}-\delta_{[B]}\big)=\chi_{A\cup B}-\chi_A-\chi_B=0 .
    \]
    Therefore, by linearity and continuity of $T$ it follows that $\mathcal N\subseteq \ker T$. Hence $T$ induces a bounded linear map $\widetilde T\colon\mathcal F(\mathfrak A_\mu)/\mathcal N\to L^1(\mu)$ defined by $\widetilde T(v+\mathcal N):=Tv$. In particular, $\widetilde T(\delta_{[A]}+\mathcal N)=\chi_A$ for every $A\in\Sigma$.

    By Lemma \ref{lem:adjoint}, it suffices to show that the adjoint $\widetilde T^*\colon L^1(\mu)^*\to(\mathcal F(\mathfrak A_\mu)/\mathcal N)^*$ is an isometric isomorphism. To do this, let us describe first this adjoint map. Since $\mu$ is finite we may identify $L^1(\mu)^*=L^\infty(\mu)$, with $\langle f,g\rangle=\int_\Omega fg\,d\mu$. On the other hand, by Lemma \ref{lem:quotient-dual} and the identification $\mathcal F(\mathfrak A_\mu)^*=\operatorname{Lip}_0(\mathfrak A_\mu)$, we may regard $(\mathcal F(\mathfrak A_\mu)/\mathcal N)^*$ as the subspace $\mathcal N^\perp$ of $\operatorname{Lip}_0(\mathfrak A_\mu)$, endowed with the Lipschitz norm. Note that an element $\tilde\varphi\in\mathcal N^\perp$ acts on the quotient by $\langle v+\mathcal N,\tilde\varphi\rangle=\langle v,\tilde\varphi\rangle$, and in particular $\langle\delta_{[A]}+\mathcal N,\tilde\varphi\rangle=\tilde\varphi([A])$ for $A\in\Sigma$.
 
    With these identifications, for $g\in L^\infty(\mu)$ the functional $\widetilde T^*g$ is the Lipschitz map on $\mathfrak A_\mu$ given by
    \begin{equation}\label{eq:adjoint}
    (\widetilde T^*g)([A])=\big\langle\delta_{[A]}+\mathcal N,\widetilde T^*g\big\rangle =\big\langle\widetilde T(\delta_{[A]}+\mathcal N),g\big\rangle =\int_\Omega\chi_A\,g\,d\mu=\int_A g\,d\mu,
    \end{equation}
    for all $A\in\Sigma$. Let us show that $\widetilde T^*$ is an isometry, that is, $\|\widetilde T^*g\|_{Lip}=\|g\|_\infty$ for every $g\in L^\infty(\mu)$. 
    
    On the one hand, by \eqref{eq:adjoint} we get for $A,B\in\Sigma$
    \[
    |(\widetilde T^*g)([A])-(\widetilde T^*g)([B])| =\Big|\int_\Omega(\chi_A-\chi_B)\,g\,d\mu\Big| \le\|g\|_\infty\int_\Omega|\chi_A-\chi_B|\,d\mu=\|g\|_\infty\,d_\mu([A],[B]),
    \]
    so $\|\widetilde T^*g\|_{Lip}\le\|g\|_\infty$. 
    
    On the other hand, assume without loss of generality that $\|g\|_\infty>0$ and let $0<\varepsilon<\|g\|_\infty$. By definition of the essential supremum, at least one of the sets $E_\pm:=\{\omega\in\Omega:\pm g(\omega)>\|g\|_\infty-\varepsilon\}$ has positive measure. If $\mu(E_+)>0$, then
    \[
    |(\widetilde T^*g)([E_+])-(\widetilde T^*g) ([\varnothing])|=\int_{E_+}g\,d\mu \ge(\|g\|_\infty-\varepsilon)\,\mu(E_+) =(\|g\|_\infty-\varepsilon)\,d_\mu([E_+],[\varnothing]).
    \]
    The same estimate holds with $E_-$ and $-g$ if $\mu(E_-)>0$. Hence $\|\widetilde T^*g\|_{Lip}\ge\|g\|_\infty-\varepsilon$, and since $\varepsilon$ is arbitrary, we deduce $\|\widetilde T^*g\|_{Lip}=\|g\|_\infty$.
 
    Finally, let us show that $\widetilde T^*$ is surjective. Let $\tilde\varphi\in(\mathcal F(\mathfrak A_\mu)/\mathcal N)^*=\mathcal N^\perp$ and define $L:=\|\tilde\varphi\|_{Lip}$.  Note that $\langle n,\widetilde\varphi\rangle=0$ for all $n\in\mathcal N$. In particular, for $A,B\in\Sigma$ disjoint we get
    \[
        0=\langle \delta_{[A\cup B]}-\delta_{[A]}-\delta_{[B]},\widetilde\varphi\rangle=\widetilde\varphi([A\cup B])-\widetilde\varphi([A])-\widetilde\varphi([B]).
    \]
    Therefore, $\widetilde\varphi$ satisfies the equation \eqref{eq:additive-classes} of Lemma \ref{lem:additive-lipschitz}. Consequently,  the set function $\varphi(E):=\tilde\varphi([E])$ is a countably additive signed measure with $|\varphi|\le L\mu$, so $\varphi\ll\mu$. By the Radon--Nikod\'ym theorem, there exists $g\in L^1(\mu)$ such that $\varphi(E)=\int_E g\,d\mu$ for all $E\in\Sigma$, and then $|\varphi|(E)=\int_E|g|\,d\mu$. For $F:=\{\omega\in\Omega:|g(\omega)|>L\}$ observe that
    \[
     0\le\int_F(|g|-L)\,d\mu=|\varphi|(F)-L\,\mu(F)\le0.
    \]
    Since the integrand is strictly positive on $F$, we get $\mu(F)=0$ and thus $g\in L^\infty(\mu)$. By \eqref{eq:adjoint} we deduce $\tilde\varphi([A])=\int_A g\,d\mu=(\widetilde T^*g)([A])$ for every $A\in\Sigma$. That is, $\tilde\varphi=\widetilde T^*g$.
 
    Consequently, $\widetilde T^*$ is an isometric isomorphism of $L^1(\mu)^*$ onto $(\mathcal F(\mathfrak A_\mu)/\mathcal N)^*$. Since $\mathcal F(\mathfrak A_\mu)/\mathcal N$ and $L^1(\mu)$ are Banach spaces, by Lemma \ref{lem:adjoint} we conclude that $\widetilde T$ is an isometric isomorphism of $\mathcal F(\mathfrak A_\mu)/\mathcal N$ onto $L^1(\mu)$.
\end{proof}

\begin{corollary}\label{cor:universal-L1}
    Let $X$ be a Banach space and let $\psi\colon\mathfrak A_\mu\to X$ be a Lipschitz map such that $\psi([A\cup B])=\psi([A])+\psi([B])$ for all disjoint $A,B\in\Sigma$. Then there exists a unique bounded linear operator $T_\psi\colon L^1(\mu)\to X$ such that $T_\psi(\chi_A)=\psi([A])$ for every $A\in\Sigma$. Moreover, $\|T_\psi\|=\|\psi\|_{Lip}$.
\end{corollary}
 
\begin{proof}
    Taking $A=B=\varnothing$ in the additivity condition gives $\psi([\varnothing])=2\psi([\varnothing])$, so $\psi([\varnothing])=0$ and $\psi\in\operatorname{Lip}_0(\mathfrak A_\mu,X)$. By the universal property of the free space (Theorem~\ref{thm:universal}), there is a bounded linear operator $S\colon\mathcal F(\mathfrak A_\mu)\to X$ with $S(\delta_{[A]})=\psi([A])$ for all $A\in\Sigma$ and $\|S\|=\|\psi\|_{Lip}$. By the additivity of $\psi$, $S$ vanishes on the generators of $\mathcal N$, hence on $\mathcal N$ by linearity and continuity. As in the proof of Theorem~\ref{thm:free-quotient}, $S$ factors through the quotient: $\widetilde S(v+\mathcal N):=Sv$ defines a bounded linear operator $\widetilde S\colon\mathcal F(\mathfrak A_\mu)/\mathcal N\to X$ with $\|\widetilde S\|\le\|S\|$. Let $\widetilde T$ be the isometric isomorphism of Theorem~\ref{thm:free-quotient} and define $T_\psi:=\widetilde S\circ\widetilde T^{-1}$. Then
\[
    T_\psi(\chi_A)=\widetilde S(\delta_{[A]}+\mathcal N)=\psi([A]),\qquad A\in\Sigma,
\]
and $\|T_\psi\|\le\|\widetilde S\|\le\|\psi\|_{Lip}$, since $\widetilde T^{-1}$ is an
isometry. Conversely, for all $A,B\in\Sigma$,
\[
    \|\psi([A])-\psi([B])\|=\|T_\psi(\chi_A-\chi_B)\|\le\|T_\psi\|\,\|\chi_A-\chi_B\|_{L^1(\mu)}
    =\|T_\psi\|\,d_\mu([A],[B]),
\]
so $\|\psi\|_{Lip}\le\|T_\psi\|$. Uniqueness follows from the linearity and
continuity of $T_\psi$ and the density of simple functions in $L^1(\mu)$.
\end{proof}

\section{Metric measures as self-contained nonlinear structures}\label{sec:intrinsic}

Definition \ref{def:metric-measure} describes a metric measure through a vector-measure representation, that is, through a biLipschitz embedding of its range into a Banach space. In this section we study to what extent this representation can be dispensed with. In particular we address three questions. First, we show that metric measures admit an intrinsic description: every metric measure is a Lipschitz PCM homomorphism defined on a metric PCM realization of $\Sigma$ and taking values in its range, endowed with a suitable partial operation. Second, we show that this description does not characterize metric measures, since the converse implication fails and the existence of a vector-measure representation imposes algebraic restrictions on the range. Finally, we characterize the metric measures that can be linearized on $L^1(\mu)$ for a scalar measure $\mu$ and, under the Radon--Nikod\'ym property, those that admit an integral representation.

\subsection{Lipschitz measures}\label{sec:lipschitz-measures}
In order to describe metric measures without reference to a Banach space, we need to endow their range with a partial operation. As we shall see in Theorem \ref{thm:metric-is-lipschitz}, the operation that arises naturally in this context is associative whenever both sides are defined, but it need not satisfy the stronger axiom (P3) of Definition \ref{def:PCM}. We therefore use the following weaker notion of PCM.

\begin{definition}\label{def:weak-pcm}
    A weak PCM is a quadruple $(M,\perp,\oplus,0)$ satisfying (P1), (P2) and
    \begin{enumerate}
        \item[(P3$'$)] if $x\perp y$, $(x\oplus y)\perp z$, $y\perp z$ and $x\perp(y\oplus z)$, then $(x\oplus y)\oplus z=x\oplus(y\oplus z)$.
    \end{enumerate}
    A (complete) weak metric PCM is a weak PCM endowed with a (complete) metric satisfying (P4). PCM homomorphisms, summable sequences and $\sigma$-additive homomorphisms are defined as in Section \ref{sec:PCM}.
\end{definition}
 
Clearly, every PCM is a weak PCM. Lemma \ref{lem:sigma-additive} remains valid when the target is a weak metric PCM, with the same proof, since it only uses the recursive definition of finite sums, the homomorphism property and continuity.
 
By Theorem \ref{thm:factorization-metric}, every metric measure $m$ factors as $m=[m]\circ q_\nu$, where $(\mathfrak A_\nu,q_\nu)$ is a metric PCM realization of $\Sigma$ and $[m]$ is a Lipschitz map into the range of $m$. No Banach space is involved in this factorization. This motivates the following definition, in which the range is only required to carry the structure of a weak metric PCM.
 
\begin{definition}\label{def:lipschitz-measure}
    Let $(M,\perp,\oplus,0_M,d)$ be a complete weak metric PCM. A set function $m\colon\Sigma\to M$ is a Lipschitz measure if there exist a metric PCM realization $(U,q)$ of $\Sigma$ and a Lipschitz PCM homomorphism $T\colon U\to M$ such that $m=T\circ q$.
\end{definition}
 
By Lemma \ref{lem:sigma-additive}, the map $T$ in Definition \ref{def:lipschitz-measure} is $\sigma$-additive. Together with (R2), this shows that a Lipschitz measure is countably additive in the sense of the partial operation of $M$. That is, for every sequence $(A_i)_i$ of pairwise disjoint sets in $\Sigma$, the sequence $(m(A_i))_i$ is summable in $M$ and $m(\bigcup_{i=1}^\infty A_i)=\bigoplus_{i=1}^\infty m(A_i)$.
 
We now show that every metric measure is a Lipschitz measure.
 
\begin{theorem}\label{thm:metric-is-lipschitz}
Let $m\colon\Sigma\to M$ be a metric measure with vector-measure representation
$\nu=\iota\circ m$, where $(M,d,0_M)$ is complete and $\iota\colon M\to X$ is a
biLipschitz embedding with constants $0<c\le C$. For $x,y\in M$ define
$x\perp y$ if and only if $\iota(x)+\iota(y)\in\iota(M)$, and in that case
\[
    x\oplus y:=\iota^{-1}\big(\iota(x)+\iota(y)\big).
\]
Then:
\begin{enumerate}
    \item[(a)] $(M,\perp,\oplus,0_M,d)$ is a complete weak metric PCM, and
    $\iota\colon M\to(X,+,0)$ is a biLipschitz PCM homomorphism;
    \item[(b)] if $A,B\in\Sigma$ are disjoint, then $m(A)\perp m(B)$ and
    $m(A)\oplus m(B)=m(A\cup B)$. In particular, on such pairs the operation does not depend on the representation;
    \item[(c)] the map $[m]\colon\mathfrak A_\nu\to M$ of
    Theorem~\ref{thm:factorization-metric} is a $\sigma$-additive PCM homomorphism
    from $(\mathfrak A_\nu,\perp_\nu,\oplus_\nu,[\varnothing],d_\nu)$ into
    $(M,\perp,\oplus,0_M,d)$ with $\|[m]\|_{Lip}\le1/c$.
\end{enumerate}
Consequently, $m$ is a Lipschitz measure, and the following diagram commutes:
\[
\begin{tikzcd}
    (\Omega,\Sigma) \arrow[r,"m"] \arrow[d,"q_\nu"'] & (M,\oplus,d) \arrow[d,hook,"\iota"] \\
    (\mathfrak A_\nu,\oplus_\nu,d_\nu) \arrow[ur,"{[m]}"] & (X,+,\|\cdot\|)
\end{tikzcd}
\]
\end{theorem}
 
\begin{proof}
First recall that $\iota(0_M)=\iota(m(\varnothing))=\nu(\varnothing)=0$. Hence
$\iota(0_M)+\iota(x)=\iota(x)\in\iota(M)$, so $0_M\perp x$ and $0_M\oplus x=x$,
which is (P1). Axiom (P2) follows from the commutativity of the sum in $X$. For
(P3$'$), if all the sums involved are defined, then
\[
    \iota\big((x\oplus y)\oplus z\big)=\iota(x)+\iota(y)+\iota(z)
    =\iota\big(x\oplus(y\oplus z)\big),
\]
and the injectivity of $\iota$ gives $(x\oplus y)\oplus z=x\oplus(y\oplus z)$.
 
    For (P4), let $x_n\to x$ and $y_n\to y$ in $M$ with $x_n\perp y_n$ for every $n$. Since $\iota$ is continuous we get $\iota(x_n)+\iota(y_n)\to\iota(x)+\iota(y)$. Moreover, since $M$ is complete and $\iota$ is biLipschitz, then $\iota(M)$ is complete too. Thus, $\iota(M)$ is closed in $X$. As $\iota(x_n)+\iota(y_n)\in\iota(M)$ for every $n$, we get $\iota(x)+\iota(y)\in\iota(M)$. That is, $x\perp y$. Furthermore,
    \[
    d(x_n\oplus y_n,x\oplus y)\le\frac1c\big\|\iota(x_n)+\iota(y_n)-\iota(x)-\iota(y)\big\| \le\frac Cc\big(d(x_n,x)+d(y_n,y)\big)\longrightarrow0 .
    \]
    Finally, by definition of $\oplus$, we have $\iota(x\oplus y)=\iota(x)+\iota(y)$ whenever $x\perp y$, and $\iota(0_M)=0$. Therefore, $\iota$ is a PCM homomorphism. This proves (a).
 
    To prove (b) first note that, if $A\cap B=\varnothing$, then
    \[
        \iota(m(A))+\iota(m(B))=\nu(A)+\nu(B)=\nu(A\cup B)=\iota(m(A\cup B))\in\iota(M)
    \]
    Hence $m(A)\perp m(B)$ and $m(A)\oplus m(B)=m(A\cup B)$, which only depends on $m$.
 
    On the other hand, by Theorem \ref{thm:factorization-metric}(a) we have that $[m]$ is well defined, $m=[m]\circ q_\nu$ and $\|[m]\|_{Lip}\le1/c$. Clearly $[m]([\varnothing])=m(\varnothing)=0_M$. Moreover, let $[A]\perp_\nu[B]$, that is, let $A\cap B$ be $\nu$-null. By Proposition \ref{prop:realization-vector}(b), $\nu(A\cup B)=\nu(A)+\nu(B)$, and therefore
    \[
        \iota\big([m]([A])\big)+\iota\big([m]([B])\big)=\nu(A)+\nu(B)=\nu(A\cup B) =\iota\big([m]([A]\oplus_\nu[B])\big)\in\iota(M).
    \]
    Hence $[m]([A])\perp[m]([B])$ and $[m]([A]\oplus_\nu[B])=[m]([A])\oplus[m]([B])$. Since $[m]$ is Lipschitz, it is $\sigma$-additive by Lemma \ref{lem:sigma-additive}. This proves (c).
 
    The last assertion follows from (a), (c) and the fact that $(\mathfrak A_\nu,q_\nu)$ is a metric PCM realization of $\Sigma$ (Proposition~\ref{prop:realization-vector}).
\end{proof}
 
The following remark shows that the weak notion of PCM cannot be replaced by Definition \ref{def:PCM}, and that the independence of the representation in Theorem \ref{thm:metric-is-lipschitz}(b) cannot be extended to arbitrary pairs.
 
\begin{remark}\label{rem:intrinsic}
    Let $\lambda$ be Lebesgue measure on $\Omega=[0,2]$ and consider the scalar measure
    \[
        \nu(A):=\lambda(A\cap[0,1))-\lambda(A\cap[1,2]).
    \]
    Since the range of $\nu$ is $[-1,1]$, then $m:=\nu$ is a metric measure with values in $M=[-1,1]$ for $\iota$ the inclusion. The operation of Theorem~\ref{thm:metric-is-lipschitz} is $x\oplus y=x+y$, defined if and only if $x+y\in[-1,1]$. For $x=-1$ and $y=z=1$ we have $x\perp y$, $x\oplus y=0$ and $(x\oplus y)\perp z$, but $y+z=2\notin M$. Hence (P3) fails.
    
    The same conclusion holds if the operation is only defined on pairs that arise from disjoint sets. Define $x\perp' y$ if there exist disjoint $A,B\in\Sigma$ with $x=m(A)$ and $y=m(B)$, and in that case $x\oplus' y:=m(A\cup B)$. Note that this operation is well defined by Theorem \ref{thm:metric-is-lipschitz}(b). Take again $x=-1$ and $y=z=1$. Since $[1,2]$ and $[0,1)$ are disjoint, with $m([1,2])=-1$ and $m([0,1))=1$, we have $x\perp' y$ and $x\oplus' y=m([0,2])=0$. Since $0=m(\varnothing)$ and $1=m([0,1))$, we also have $(x\oplus' y)\perp' z$. However, $y\perp' z$ does not hold. Indeed, if $B\in\Sigma$ satisfies $m(B)=1$, then
    \[
        \lambda(B\cap[0,1))-\lambda(B\cap[1,2])=1,
    \]
    and since $\lambda(B\cap[0,1))\le1$ and $\lambda(B\cap[1,2])\ge0$, we get $\lambda([0,1)\setminus B)=0$. Hence, if $B,B'\in\Sigma$ satisfy $m(B)=m(B')=1$, then $[0,1)\setminus(B\cap B')$ is $\lambda$-null, so $\lambda(B\cap B')\ge1$ and $B$ and $B'$ are not disjoint. Therefore (P3) also fails for $\oplus'$.

    On the other hand, let $\Omega=\{a,b\}$, $\Sigma=2^\Omega$, and the metric measure given by 
    \[
        m(\varnothing)=0, \quad m(\{a\})=1, \quad m(\{b\})=2,\quad  m(\Omega)=3,
    \]
    with values in $M=\{0,1,2,3\}\subset\mathbb R$. Both the inclusion $\iota\colon M\to\mathbb R$ and the map $\iota'\colon M\to\mathbb R$ given by
    \[
        \iota'(0)=0, \quad \iota'(1)=1, \quad \iota'(2)=3, \quad\iota'(3)=4,
    \]
    are biLipschitz embeddings for which $\iota\circ m$ and $\iota'\circ m$ are additive. With $\iota$ we get $1\oplus1=2$, whereas with $\iota'$ the sum $1\oplus1$ is not defined, since $2\notin\iota'(M)=\{0,1,3,4\}$. Hence the partial operation of Theorem \ref{thm:metric-is-lipschitz} depends on the chosen representation. In contrast, on the only non-trivial pair coming from disjoint sets both representations give $m(\{a\})\oplus m(\{b\})=m(\Omega)=3$, in accordance with Theorem \ref{thm:metric-is-lipschitz}(b). Therefore, the independence with respect to the representation cannot be extended to pairs that do not arise from disjoint sets.
\end{remark}
 
Theorem \ref{thm:metric-is-lipschitz} shows that every metric measure is a Lipschitz measure. It is natural to ask whether the converse holds, that is, whether the intrinsic description of Definition \ref{def:lipschitz-measure} characterizes metric measures. The answer is negative. The reason is that the existence of an additive biLipschitz representation imposes algebraic restrictions on the range, which the next result makes explicit.
 
\begin{proposition}\label{prop:necessary}
Let $m\colon\Sigma\to M$ be a metric measure. Then:
\begin{enumerate}
    \item[(a)] If $A,B,D\in\Sigma$ satisfy $A\cap D=B\cap D=\varnothing$
    and $m(A\cup D)=m(B\cup D)$, then $m(A)=m(B)$;
    \item[(b)] If $A_1,\dots,A_k\in\Sigma$ are pairwise disjoint,
    $m(A_i)=m(A_1)$ for all $i$, and $m\big(\bigcup_{i=1}^kA_i\big)=0_M$, then
    $m(A_1)=0_M$.
\end{enumerate}
\end{proposition}
 
\begin{proof}
Let $\nu=\iota\circ m$ be a vector-measure representation of $m$.
 
By the additivity of $\nu$ it follows that
\[
    \nu(A)+\nu(D)=\nu(A\cup D)=\iota\big(m(A\cup D)\big)
    =\iota\big(m(B\cup D)\big)=\nu(B\cup D)=\nu(B)+\nu(D).
\]
Hence $\iota(m(A))=\nu(A)=\nu(B)=\iota(m(B))$, and $m(A)=m(B)$ because $\iota$
is injective. This proves (a).
 
In order to get (b) write $x:=m(A_1)$. By additivity,
\[
    k\iota(x)=\sum_{i=1}^k\nu(A_i)=\nu\big(\bigcup_{i=1}^kA_i\big)=\iota(0_M)=0.
\]
Hence $\iota(x)=0=\iota(0_M)$, and $x=0_M$ by injectivity.
\end{proof}
 
The following example shows that condition (b) of Proposition \ref{prop:necessary} may fail for a Lipschitz measure. Consider the unit circle $\mathbb S^1=\{z\in\mathbb C\colon |z|=1\}$ with the metric $|z-w|$ and the complex product. Since $\mathbb S^1$ is closed in $\mathbb C$ and the product is continuous, it is a complete metric PCM with $\perp=\mathbb S^1\times\mathbb  S^1$ and zero element 1.
 
\begin{example}\label{ex:circle}
Let $\lambda$ be Lebesgue measure on $\Omega=[0,2\pi]$ and $m(A):=e^{i\lambda(A)}\in\mathbb S^1$.
 
Let us show first that $m$ is a Lipschitz measure. Consider the metric PCM realization $(\mathfrak A_\lambda,q_\lambda)$ of Proposition \ref{prop:realization-vector}. Since $|e^{is}-e^{it}|=2|\sin\frac{s-t}2|\le|s-t|$ for all $s,t\in\mathbb R$, then
\[
    |m(A)-m(B)|\le|\lambda(A)-\lambda(B)|\le\lambda(A\Delta B)=d_\lambda([A],[B]).
\]
Hence $[m]([A]):=m(A)$ is a well-defined $1$-Lipschitz map
$[m]\colon\mathfrak A_\lambda\to\mathbb S^1$ with $m=[m]\circ q_\lambda$. Clearly
$[m]([\varnothing])=1$, and if $\lambda(A\cap B)=0$, then
$\lambda(A\cup B)=\lambda(A)+\lambda(B)$, so $m(A\cup B)=m(A)\,m(B)$. Thus $[m]$ is
a Lipschitz PCM homomorphism, and $m$ is a Lipschitz measure.
 
However, $m$ is not a metric measure. Indeed, let $A_1=[0,\pi)$ and $A_2=[\pi,2\pi]$. Note that $A_1$ and $A_2$ are disjoint, $m(A_1)=m(A_2)=e^{i\pi}=-1$ and $m(A_1\cup A_2)=e^{2\pi i}=1$, which is the zero element of $\mathbb S^1$, while $-1\neq1$. This contradicts Proposition \ref{prop:necessary}(b) with $k=2$.
\end{example}
 
\begin{corollary}\label{cor:strict}
    Every metric measure is a Lipschitz measure, but not every Lipschitz measure is a metric measure.
\end{corollary}

\subsection{Integral representation of metric measures}\label{sec:integral-representation}
 
By Theorem \ref{thm:factorization-metric}, every metric measure is Lipschitz with respect to the Fr\'echet--Nikod\'ym metric $d_\nu$ of any of its representations. This condition is automatic and does not depend on the particular metric measure. In the classical theory, the regularity conditions that lead to integral representations are formulated with respect to a fixed scalar control measure. The corresponding notion for metric measures is the following.
 
\begin{definition}\label{def:mu-lipschitz}
Let $\mu$ be a finite positive measure on $\Sigma$ and let $(M,d)$ be a metric
space. A set function $m\colon\Sigma\to M$ is \emph{$\mu$-Lipschitz} if there is
$L\ge0$ such that
\[
    d\big(m(A),m(B)\big)\le L\,\mu(A\Delta B)\qquad\text{for all }A,B\in\Sigma .
\]
\end{definition}
 
This condition only involves $m$, the metric of $M$ and $\mu$. The next result
shows that it is exactly what is needed to linearize a metric measure on
$L^1(\mu)$ and, under the Radon--Nikod\'ym property, to represent it as an
integral.
 
\begin{theorem}\label{thm:integral-representation}
Let $m\colon\Sigma\to M$ be a metric measure with vector-measure representation
$\nu=\iota\circ m$, where $\iota\colon M\to X$ is a biLipschitz embedding with
constants $0<c\le C$, and let $\mu$ be a finite positive measure on $\Sigma$.
The following statements are equivalent:
\begin{enumerate}
    \item[(a)] $m$ is $\mu$-Lipschitz;
    \item[(b)] there exists a bounded linear operator $T_m\colon L^1(\mu)\to X$
    such that
    \[
        m(A)=\iota^{-1}\big(T_m(\chi_A)\big)\qquad\text{for all }A\in\Sigma .
    \]
\end{enumerate}
If, moreover, $X$ has the Radon--Nikod\'ym property, then (a) and (b) are also
equivalent to:
\begin{enumerate}
    \item[(c)] there exists a Bochner integrable function $g\colon\Omega\to X$
    with $\|g(\cdot)\|\in L^\infty(\mu)$ such that
    \[
        m(A)=\iota^{-1}\Big(\int_A g\,d\mu\Big)\qquad\text{for all }A\in\Sigma .
    \]
\end{enumerate}
\end{theorem}
 
\begin{proof}
Assume (a), with constant $L$. If $\mu(A\Delta B)=0$, then $d(m(A),m(B))=0$, so
$m$, and hence $\nu=\iota\circ m$, is constant on the classes of
$\mathfrak A_\mu$. Therefore $\psi([A]):=\nu(A)$ defines a map
$\psi\colon\mathfrak A_\mu\to X$. It is Lipschitz, since
\[
    \|\psi([A])-\psi([B])\|=\|\iota(m(A))-\iota(m(B))\|\le C\,d\big(m(A),m(B)\big)
    \le CL\,d_\mu([A],[B]),
\]
and it satisfies $\psi([A\cup B])=\psi([A])+\psi([B])$ for disjoint
$A,B\in\Sigma$, because $\nu$ is additive. By Corollary~\ref{cor:universal-L1}
there is a bounded linear operator $T_m\colon L^1(\mu)\to X$ with
$T_m(\chi_A)=\nu(A)=\iota(m(A))$ for all $A\in\Sigma$, and $\|T_m\|\le CL$. Since
$\iota$ is injective, $m(A)=\iota^{-1}(T_m(\chi_A))$, which is (b).
 
Conversely, assume (b). For $A,B\in\Sigma$,
\[
    d\big(m(A),m(B)\big)\le\frac1c\,\|\iota(m(A))-\iota(m(B))\|
    =\frac1c\,\|T_m(\chi_A-\chi_B)\|\le\frac{\|T_m\|}{c}\,\mu(A\Delta B),
\]
so $m$ is $\mu$-Lipschitz with constant $\|T_m\|/c$.
 
Assume now that $X$ has the Radon--Nikod\'ym property and that (b) holds. For
$E\in\Sigma$ we have $\nu(E)=\iota(m(E))=T_m(\chi_E)$, and hence
$\|\nu(E)\|\le\|T_m\|\,\mu(E)$. If $E_1,\dots,E_n$ is a partition of $E$, then
$\sum_{i=1}^n\|\nu(E_i)\|\le\|T_m\|\sum_{i=1}^n\mu(E_i)=\|T_m\|\,\mu(E)$, so
$|\nu|(E)\le\|T_m\|\,\mu(E)$. In particular, $\nu$ has bounded variation and
$\nu\ll\mu$. By the Radon--Nikod\'ym property (Section~\ref{sec:vector-measures}),
there is a Bochner integrable function $g\colon\Omega\to X$ such that
$\nu(E)=\int_E g\,d\mu$ for all $E\in\Sigma$. By \cite[Lemma~III.1.4]{diestelmeasures},
applied to $T_m$, this implies that $g\in L^\infty(\mu,X)$, with
$\|g\|_\infty=\|T_m\|$, and that $T_m(f)=\int_\Omega f\,g\,d\mu$ for every
$f\in L^1(\mu)$. In particular,
$m(A)=\iota^{-1}\big(T_m(\chi_A)\big)=\iota^{-1}\big(\int_A g\,d\mu\big)$ for every
$A\in\Sigma$, which is (c).
 
Finally, assume (c). Then $\iota(m(A))=\int_A g\,d\mu$ for every $A\in\Sigma$, and
therefore
\[
    d\big(m(A),m(B)\big)\le\frac1c\,\Big\|\int_\Omega(\chi_A-\chi_B)\,g\,d\mu\Big\|
    \le\frac1c\int_\Omega|\chi_A-\chi_B|\,\|g\|\,d\mu
    \le\frac{\big\|\,\|g\|\,\big\|_{L^\infty(\mu)}}{c}\,\mu(A\Delta B),
\]
so (a) holds.
\end{proof}

\section{Multiplicative and set-valued measures}

In this section we relate the results of Sections~3 and~4 to two classical classes of nonlinear set functions: multiplicative set functions, which transform disjoint unions into products, and set-valued measures, in which addition is given by the Minkowski sum. We show that, whenever the codomain admits a linearization compatible with this operation, such set functions are metric measures and the operation provided by Theorem \ref{thm:metric-is-lipschitz} coincides with the original one. Consequently, the factorization and representation results of the previous sections admit a direct interpretation in both settings. 

We first consider multiplicative set functions.

\begin{remark}
    Let $(Y,\rho)$ be a complete metric space endowed with an associative operation $\odot$ with neutral element $e$, and let $m\colon\Sigma\to Y$ satisfy $m(\varnothing)=e$ and
    \[
        m\Big(\bigcup_{i=1}^\infty A_i\Big)=\lim_{n\to\infty}m(A_1)\odot\dots\odot m(A_n)
    \]
    for every sequence $(A_i)_i$ of pairwise disjoint sets in $\Sigma$. In particular, $m(A\cup B)=m(A)\odot m(B)$ whenever $A\cap B=\varnothing$. 
    
    Assume that $m$ admits a ``logarithm'' on its range, that is, there exists a Banach space $X$ and a biLipschitz map $\varphi\colon m(\Sigma)\to X$ such that
    \[
        \varphi\big(m(A)\odot m(B)\big)=\varphi\big(m(A)\big)+\varphi\big(m(B)\big) \qquad\text{whenever }A\cap B=\varnothing .
    \]
    Then $\nu:=\varphi\circ m$ is finitely additive. Since $m(A_1)\odot\dots\odot m(A_n)=m(A_1\cup\dots\cup A_n)$ and $\varphi$ is Lipschitz, $\nu$ is also countably additive. By Remark \ref{rem:range}, $m$ is a metric measure with vector-measure representation $\nu$. Moreover, the operation given by Theorem \ref{thm:metric-is-lipschitz} satisfies
    \[
        m(A)\oplus m(B) =\varphi^{-1}\big(\varphi(m(A))+\varphi(m(B))\big)=m(A)\odot m(B)
    \]
    for disjoint $A,B\in\Sigma$. Therefore the product is recovered, and Theorem \ref{thm:integral-representation} yields representations of the form $m(A)=\varphi^{-1}\big(\int_Ag\,d\mu\big)$ whenever $m$ is $\mu$-Lipschitz and $X$ has the Radon--Nikod\'ym property. 
    
    Conversely, by Theorem \ref{thm:metric-is-lipschitz}, every metric measure is multiplicative in this sense with respect to the partial operation $\oplus$. The embedding $\iota$ of any of its vector-measure representations plays the role of the logarithm.

    For instance, let $Y=[0,\infty)$ with the usual product, and assume that $m$ takes values in $(0,\infty)$. Since the logarithm is continuous on $(0,\infty)$ we get that $\log\circ m$ is a real measure. Hence it is bounded by its total variation $R$, and $m(\Sigma)\subseteq[e^{-R},e^{R}]$. By the mean value theorem, $\log$ is biLipschitz on this interval, so the above applies with $X=\mathbb R$ and $\varphi=\log$. In particular, $m$ is $\mu$-Lipschitz if and only if $m(A)=\exp\big(\int_Ag\,d\mu\big)$ for some $g\in L^\infty(\mu)$. On the other hand, the set function of Example \ref{ex:circle} transforms disjoint unions into products in the unit circle, but it is not a metric measure, and in particular it admits no logarithm on its range.
\end{remark}

We now turn to set-valued measures, in which addition is given by the Minkowski sum.

\begin{example}\label{ex:aumann}
    Let $(\Omega,\Sigma,\mu)$ be a finite measure space, let $X=\mathbb R^n$, and let $\mathscr K_c^0(X)$ be the family of all non-empty compact convex subsets of $X$ containing the origin, endowed with the Hausdorff metric $d_H$ and the Minkowski sum
    \[
        K\oplus L=K+L:=\{k+l:\ k\in K,\ l\in L\}.
    \]
    The Minkowski sum of two sets in $\mathscr K_c^0(X)$ belongs to $\mathscr K_c^0(X)$, the operation is commutative and associative, and $\{0\}$ is its neutral element. It is also continuous, since
    \begin{equation}\label{eq:hausdorff-sum}
        d_H(K+L,K'+L')\le d_H(K,K')+d_H(L,L'),\qquad K,K',L,L'\in\mathscr K_c^0(X).
    \end{equation}
    The space of non-empty compact convex subsets of $X$ is complete for $d_H$ \cite{aubin2009set}, and $\mathscr K_c^0(X)$ is closed in it, because a limit of sets containing $0$ also contains $0$. Therefore $(\mathscr K_c^0(X),\oplus,\{0\},d_H)$ is a complete metric commutative monoid, that is, a complete metric PCM with $\perp=\mathscr K_c^0(X)\times\mathscr K_c^0(X)$.

    Let $F\colon\Omega\to\mathscr K_c^0(X)$ be a measurable set-valued map which is integrably bounded, that is, the function $r(\omega):=\sup\{\|x\|:\ x\in F(\omega)\}$ belongs to $L^1(\mu)$. An integrable selection of $F$ is a function $f\in L^1(\mu,X)$ such that $f(\omega)\in F(\omega)$ for $\mu$-almost every $\omega\in\Omega$. The Aumann integral of $F$ over $A\in\Sigma$ is the set of the Bochner integrals over $A$ of all integrable selections of $F$ \cite{aubin2009set}, and we define $m\colon\Sigma\to\mathscr K_c^0(X)$ by
    \[
        m(A):=\int_AF\,d\mu=\left\{\int_Af\,d\mu:\ f\in L^1(\mu, X), f(\omega)\in F(\omega)\, \mu\text{-a.e.}\right\},\qquad A\in\Sigma .
    \]
    By the standard properties of the Aumann integral in finite-dimensional spaces \cite{aubin2009set}, $m(A)$ is a non-empty compact convex subset of $X$, and it contains $0$ because the zero function is a selection of $F$. Hence $m$ takes values in $\mathscr K_c^0(X)$, and $m(\varnothing)=\{0\}$.

    Note that the set function $m$ transforms disjoint unions into Minkowski sums, that is,
    \begin{equation}\label{eq:aumann-additive}
        m(A\cup B)=m(A)\oplus m(B)\qquad\text{whenever }A\cap B=\varnothing .
    \end{equation}
    Indeed, if $f$ is an integrable selection of $F$, then $\int_{A\cup B}f\,d\mu=\int_Af\,d\mu+\int_Bf\,d\mu$, which belongs to $m(A)\oplus m(B)$. Conversely, if $f_A$ and $f_B$ are integrable selections of $F$, the function equal to $f_A$ on $A$, to $f_B$ on $B$ and to $0$ elsewhere is again an integrable selection of $F$, because $0\in F(\omega)$ for every $\omega$, and its integral over $A\cup B$ is $\int_Af_A\,d\mu+\int_Bf_B\,d\mu$. In addition, every integrable selection satisfies $\|f\|\le r$ $\mu$-almost everywhere, so that
    \begin{equation}\label{eq:aumann-bound}
        d_H\big(m(E),\{0\}\big)=\sup\{\|x\|:\ x\in m(E)\}\le\int_Er\,d\mu,\qquad E\in\Sigma .
    \end{equation}

    Let us show that $m$ is a Lipschitz measure. Let $\lambda_r(E):=\int_Er\,d\mu$, which is a finite positive measure on $\Sigma$, and consider the metric PCM realization $(\mathfrak A_{\lambda_r},q_{\lambda_r})$ of Proposition~\ref{prop:realization-vector}. Let $A,B\in\Sigma$. By \eqref{eq:aumann-additive}, $m(A)=m(A\cap B)\oplus m(A\setminus B)$ and $m(B)=m(A\cap B)\oplus m(B\setminus A)$. Applying \eqref{eq:hausdorff-sum} with $K=K'=m(A\cap B)$, the triangle inequality and \eqref{eq:aumann-bound}, we obtain
    \begin{align*}
    d_H\big(m(A),m(B)\big)&\le d_H\big(m(A\setminus B),m(B\setminus A)\big)\\
    &\le d_H\big(m(A\setminus B),\{0\}\big)+d_H\big(\{0\},m(B\setminus A)\big)\\
    &\le\int_{A\Delta B}r\,d\mu=d_{\lambda_r}([A],[B]).
    \end{align*}
    Consequently, $m(A)=m(B)$ whenever $\lambda_r(A\Delta B)=0$, and $[m]([A]):=m(A)$ defines a $1$-Lipschitz map $[m]\colon\mathfrak A_{\lambda_r}\to\mathscr K_c^0(X)$ such that $m=[m]\circ q_{\lambda_r}$. This map is a PCM homomorphism. Indeed, $[m]([\varnothing])=\{0\}$, and if $[A]\perp_{\lambda_r}[B]$, that is, $\lambda_r(A\cap B)=0$, then $m(A\cap B)=\{0\}$ by \eqref{eq:aumann-bound}. Therefore, $m(A)=m(A\setminus B)$ and, by \eqref{eq:aumann-additive},
    \[
        [m]\big([A]\oplus_{\lambda_r}[B]\big)=m(A\cup B)=m(A\setminus B)\oplus m(B)=[m]([A])\oplus[m]([B]).
    \]
    Therefore, $m$ is a Lipschitz measure, with $(U,q)=(\mathfrak A_{\lambda_r},q_{\lambda_r})$ and $T=[m]$ in Definition~\ref{def:lipschitz-measure}. In particular, by Lemma~\ref{lem:sigma-additive} and condition (R2) for $q_{\lambda_r}$, the set function $m$ is $\sigma$-additive with respect to $d_H$: for every sequence $(A_i)_i$ of pairwise disjoint sets in $\Sigma$, the finite Minkowski sums $m(A_1)\oplus\dots\oplus m(A_n)$ converge in $d_H$ to $m\big(\bigcup_{i=1}^\infty A_i\big)$.

    Finally, we show that $m$ is a metric measure. Let $S_{X^*}$ be the unit sphere of $X^*$ and consider the support-function embedding
    \[
        \iota\colon\mathscr K_c^0(X)\to C(S_{X^*}),\qquad \iota(K)=h_K,\qquad h_K(x^*)=\sup_{x\in K}x^*(x).
    \]
    It is an isometry for $d_H$ and satisfies $\iota(K\oplus L)=\iota(K)+\iota(L)$ \cite{aubin2009set}. By \eqref{eq:aumann-additive}, $\nu:=\iota\circ m$ is finitely additive and, by the $\sigma$-additivity of $m$ and the isometry of $\iota$, it is a $C(S_{X^*})$-valued vector measure. Thus $m$ is a metric measure with vector-measure representation $\nu$, and the following diagram commutes:
    \[
    \begin{tikzcd}
        (\Omega,\Sigma) \arrow[rr,"m"] \arrow[d,"q_{\lambda_r}"'] & & (\mathscr K_c^0(X),\oplus,d_H) \arrow[d,hook,"\iota"] \\ (\mathfrak A_{\lambda_r},\oplus_{\lambda_r},d_{\lambda_r}) \arrow[urr,"{[m]}"] & & C(S_{X^*})
    \end{tikzcd}
    \]
    Hence $m$ is both a Lipschitz measure and a metric measure, and its measure-theoretic structure is already described by the metric PCM factorization $m=[m]\circ q_{\lambda_r}$, without using the representation $\iota$.
\end{example}

Since $h_K+h_L=h_{K+L}$ for all $K,L\in\mathscr K_c^0(X)$, the partial operation given by Theorem \ref{thm:metric-is-lipschitz} for the representation $\nu=\iota\circ m$ is defined for every pair of elements and coincides with the Minkowski sum. Consequently, the PCM structure used in Example \ref{ex:aumann} coincides with the canonical structure provided by Theorem \ref{thm:metric-is-lipschitz}.

Furthermore, the map $\psi\colon\mathfrak A_{\lambda_r}\to C(S_{X^*})$ defined by $\psi([A]):=h_{m(A)}$ is $1$-Lipschitz by Example \ref{ex:aumann} and satisfies $\psi([A\cup B])=\psi([A])+\psi([B])$ for disjoint $A,B\in\Sigma$. By Corollary \ref{cor:universal-L1} there exists a unique bounded linear operator $T\colon L^1(\lambda_r)\to C(S_{X^*})$ with $T(\chi_A)=h_{m(A)}$ for every $A\in\Sigma$, and $\|T\|\le1$. Note that $T$ is the restriction of the integration map $I_\nu$ to
$L^1(\lambda_r)$. Indeed, by \eqref{eq:aumann-bound} it follows that $\|\nu(E)\|\le\lambda_r(E)$ for every $E\in\Sigma$, so
$|\nu|\le\lambda_r$. Hence $L^1(\lambda_r)\subseteq L^1(|\nu|)\subseteq L^1(\nu)$ with continuous inclusions. Moreover,
\[
    I_\nu(\chi_A)=\nu(A)=\iota(m(A))=h_{m(A)}=T(\chi_A),\qquad A\in\Sigma.
\]
Since both operators are linear and continuous on $L^1(\lambda_r)$ and agree on characteristic functions, they coincide on $L^1(\lambda_r)$. In particular, $m$ is $\lambda_r$-Lipschitz, and $T$ is the operator given by statement (b) of Theorem \ref{thm:integral-representation} for $\lambda_r$.

\vspace{1em}

\noindent\textbf{Data availability statement.} Data sharing is not applicable to
this article, as no datasets were generated or analysed during the current study.

\noindent\textbf{Conflict of interest statement.} The authors declare that they
have no conflict of interest.

\bibliographystyle{abbrv}
\bibliography{biblio2}

\end{document}